\documentclass[12pt,a4paper]{amsart}

\usepackage[margin=1in]{geometry}
\usepackage{amsmath,amssymb,amsthm,mathtools}
\usepackage{booktabs}
\usepackage{array}
\usepackage{hyperref}
\usepackage{microtype}

\hypersetup{
    colorlinks=true,
    linkcolor=blue,
    citecolor=blue,
    urlcolor=blue,
    pdftitle={The Condorcet paradox in six-candidate elections under Impartial Anonymous Culture},
    pdfauthor={Bogdan Dumitru and Bogdan Ichim}
}

\newtheorem{theorem}{Theorem}[section]
\newtheorem{proposition}[theorem]{Proposition}
\newtheorem{lemma}[theorem]{Lemma}
\newtheorem{remark}[theorem]{Remark}

\DeclareMathOperator{\Dir}{Dirichlet}
\DeclareMathOperator{\cone}{cone}
\DeclareMathOperator{\sgn}{sgn}

\newcommand{\R}{\mathbb{R}}
\newcommand{\F}{\mathbb{F}}
\newcommand{\ind}{\mathbf{1}}

\title[The Condorcet paradox in six-candidate elections]{The Condorcet paradox in six-candidate elections under Impartial Anonymous Culture}
\dedicatory{To the memory of Winfried Bruns}
\date{}

\author[B. Dumitru]{Bogdan Dumitru}
\address{Bogdan Dumitru \\ University of Bucharest \\ Faculty of Mathematics and Computer Science \\ Str. Academiei 14 \\ 010014 Bucharest \\ Romania}
\email{bogdan.dumitru@fmi.unibuc.ro}
\author[B. Ichim]{Bogdan Ichim}
\address{Bogdan Ichim \\ University of Bucharest \\ Faculty of Mathematics and Computer Science \\ Str. Academiei 14 \\ 010014 Bucharest \\ Romania \\ and \newline
 Simion Stoilow Institute of Mathematics of the Romanian Academy \\ Research Unit 5 \\ C.P. 1-764 \\ 010702 Bucharest \\ Romania}
\email{bogdan.ichim@fmi.unibuc.ro \\ bogdan.ichim@imar.ro}

\begin{document}

\begin{abstract}
Under continuous Impartial Anonymous Culture, the frequencies of the 720
strict rankings of six candidates are uniformly distributed on a simplex.
We determine the exact probability that no candidate beats every opponent
by pairwise majority. Its decimal expansion begins $0.314425024495566461$.
Reversing all rankings and relabelling opponents reduce the problem to two
probabilities for a fixed candidate, losing to two specified opponents and
losing to four. Grouping rankings by these comparisons gives a Dirichlet
integral in each case. We evaluate the four-opponent integral modulo 43
primes and prove that its denominator divides $12^{719}$, which makes the
rational reconstruction unique. An independent finite sum checks the
two-opponent calculation, and the same method recovers the published exact
five-candidate probability.
\end{abstract}

\maketitle

\section{Introduction}

A candidate is a \emph{Condorcet winner} if, for each opponent, more voters
rank that candidate above the opponent than rank the opponent above that
candidate. Such a winner is unique when it exists. We use the term
\emph{Condorcet paradox} for the event that no Condorcet winner exists.

With $K$ candidates, an anonymous profile records how many voters choose
each of the $K!$ strict rankings. For a fixed electorate size, Impartial
Anonymous Culture (IAC) gives each such count vector equal probability.
As the electorate grows, the vector of ranking frequencies converges in
distribution to the uniform distribution on the $(K!-1)$-dimensional
ranking simplex. We call this limiting model continuous IAC. Pairwise
majorities impose linear inequalities on the frequencies, so a fixed
candidate's winning probability is the volume of a rational polytope
relative to the volume of the ranking simplex
\cite{WilsonPritchard2007,BrunsIchimSoger2019,BrunsIchim2023}.

Gehrlein and Fishburn computed the exact three-candidate probability
\cite{GehrleinFishburn1976}, and Gehrlein obtained the four-candidate
value \cite{Gehrlein2001}. For five candidates, Bruns and Ichim used
Normaliz \cite{Nmz} to compute a volume in dimension 119
\cite{BrunsIchim2023}. For six candidates, Feix and Rouet estimated the
probability of a Condorcet winner as $0.6857$ by simulation
\cite[Table~4]{FeixRouet2005}. The corresponding estimate for the paradox
is $0.3143$ (see also \cite[Table~3.6]{Gehrlein2006} and
\cite[Table~3]{DissKamwa2020}).

Gehrlein grouped rankings by a fixed candidate's comparisons with two
specified opponents \cite{Gehrlein2004} (see also
\cite[Sec.~3.7]{Gehrlein2006}). For four candidates, Sch\"urmann grouped
the 24 rankings into eight classes according to the set of opponents ranked
below a fixed candidate. By integrating a polynomial in the eight class
frequencies he recovered $1717/2048$ as the limiting probability that a
Condorcet winner exists \cite[Sec.~4]{Schuermann2013}.
For six candidates the same grouping replaces the 720 coordinates of the
719-dimensional ranking simplex by 32 group totals.
Reversing all rankings and relabelling opponents then reduce the winner
probability to the probabilities of losing to two and to four specified
opponents. Dirichlet aggregation gives the distribution of the group
frequencies for each set of retained opponents.

For four opponents the reduction leaves a polynomial integral over a
15-dimensional polytope. Repeated columns express this integral as a
multivariate truncated power \cite{Dahmen1980}. We use the basis expansion
of Xu \cite{Xu2011}, a dual form of Brion's vertex-cone formula
\cite{Brion1988} related to Lawrence's volume formula \cite{Lawrence1991}.
The five-candidate Normaliz computation also uses the Lawrence method
\cite{Bruns2023}. Here we evaluate the basis sum over finite fields and
prove a denominator bound that determines the result as a rational number.

\begin{theorem}[Six-candidate continuous-IAC probability]
\label{thm:main}
Under continuous IAC, the probability that an election with six candidates has
no Condorcet winner is the rational number $C/D$ recorded in
Appendix~\ref{app:fractions}, where
\[
 \frac{C}{D}
 =0.31442502449556646144569153209860108932495929055485\ldots .
\]
Equivalently, the probability that one fixed candidate is the Condorcet winner
is
\[
 W_6=\frac{D-C}{6D}
 =0.11426249591740558975905141131689981844584011824085\ldots .
\]
\end{theorem}

The computer-assisted proof has two stages. First we evaluate the
four-opponent loss probability modulo each of 43 primes. Then we combine
the saved residues and use a denominator bound to recover the exact
probability. Section~\ref{sec:reproducibility} gives the computational
cost of generating the residues and describes how to verify the
reconstruction.

\section{Grouping rankings and exploiting symmetry}
\label{sec:reduction}

Label the candidates $0,1,\ldots,K-1$ and fix candidate $0$.  Put $d=K-1$.
For each strict ranking $\rho$, let $p_\rho$ denote its frequency coordinate in
the continuous IAC profile; it represents the proportion of voters having
that ranking.
For positive parameters $\alpha_1,\ldots,\alpha_n$, the notation
$\Dir(\alpha_1,\ldots,\alpha_n)$ denotes the distribution on $n$ nonnegative
coordinates summing to one whose density is proportional to
$\prod_{i=1}^n x_i^{\alpha_i-1}$.  Under continuous IAC, all $K!$ parameters
equal $1$, so
\[
 (p_\rho)_\rho\sim\Dir(1,\ldots,1).
\]
Equivalently, the vector of ranking frequencies is uniformly distributed over
the simplex of $K!$ nonnegative coordinates summing to one.  Pairwise ties
form a set of measure zero, so strict and weak inequalities give the same
probabilities below.  Equalities between event indicators and sign expressions
are understood almost surely.

Write $[d]=\{1,\ldots,d\}$. For a strict ranking $\rho$, let
$S(\rho)=\{j\in[d]:\rho\text{ ranks }0\text{ above }j\}$. For each
$S\subseteq[d]$ define
\[
 q_S=\sum_{\rho:\,S(\rho)=S}p_\rho .
\]
At any electorate size and in the continuous limit, the index $\rho$
ranges over the same $K!$ strict rankings. For a finite electorate the
sum gives the fraction of voters whose ranking has $S(\rho)=S$.
In the limit it is the same linear function of the random frequency vector.

\begin{proposition}[Grouped Dirichlet law]
\label{prop:grouped}
The vector $q=(q_S)_{S\subseteq[d]}$ has distribution
\[
 q\sim\Dir(\alpha_S:S\subseteq[d]),
 \qquad
 \alpha_S=|S|!(d-|S|)!.
\]
\end{proposition}

\begin{proof}
A Dirichlet vector is the normalization of independent gamma variables whose
shapes are its parameters \cite[Sec.~XI.4, Thm.~4.1]{Devroye1986}.
Combining coordinates adds the corresponding independent gamma variables,
whose sum is again gamma with the summed shape, so the combined vector is
Dirichlet with the summed parameters.
Once $S$ is fixed, the $|S|$ candidates below candidate $0$ can be ordered in
$|S|!$ ways, and the remaining $d-|S|$ candidates above candidate $0$ can be
ordered in $(d-|S|)!$ ways.  The corresponding block therefore contains
$|S|!(d-|S|)!$ ranking types, each with Dirichlet parameter one.
\end{proof}

The frequency of voters who rank candidate $0$ above $j$ is
$\sum_{S\ni j}q_S$. The complementary frequency is
$1-\sum_{S\ni j}q_S$. Subtracting the second from the first gives
the normalized pairwise margin and hence its sign,
\[
 m_j=2\sum_{S\ni j}q_S-1,
 \qquad X_j=\sgn(m_j),\qquad 1\leq j\leq d .
\]

Candidate $0$ beats opponent $j$ if and only if $X_j=1$.  Permuting the
opponents leaves the joint distribution of $X=(X_1,\ldots,X_d)$ unchanged.
Replacing every ranking by its reverse sends $q_S$ to $q_{[d]\setminus S}$,
and hence sends $X$ to $-X$.  It follows that all odd products of distinct sign
variables have expectation zero.  For even $r\leq d$, write
\[
 s_r=\mathbb{E}[X_{j_1}\cdots X_{j_r}]
\]
for any $r$ distinct indices; symmetry under relabelling the opponents makes
this definition independent of the selected indices.
In particular, reversal symmetry gives $\mathbb{E}[X_j]=0$, while
$X_j^2=1$ outside the probability-zero tie set.  Thus $s_2$ is the ordinary
correlation between the outcomes of two pairwise contests.

For six candidates, write $W_6$ for the probability that candidate $0$ is the
Condorcet winner and $L_6$ for the probability that no Condorcet winner exists.

\begin{proposition}[Reduction to two loss probabilities]
\label{prop:sign-reduction}
For six candidates, let
\[
 I_{6,r}=\Pr(X_{1}=\cdots=X_{r}=-1),
 \qquad r\in\{2,4\}.
\]
Then
\begin{align}
 I_{6,2}&=\frac{1+s_2}{4},
 \label{eq:i62-sign}\\
 I_{6,4}&=\frac{1+6s_2+s_4}{16},
 \label{eq:i64-sign}\\
 W_6&=\frac{1+10s_2+5s_4}{32},
 \label{eq:w6-sign}\\
 L_6&=1-6W_6.
 \label{eq:l6-w6}
\end{align}
In particular,
\[
 s_2=4I_{6,2}-1,
 \qquad
 s_4=16I_{6,4}-1-6s_2.
\]
Eliminating the sign moments gives the direct reduction
\[
 W_6=\frac{1-5I_{6,2}+5I_{6,4}}{2},
 \qquad
 L_6=15\bigl(I_{6,2}-I_{6,4}\bigr)-2.
\]
\end{proposition}

\begin{proof}
Almost surely, the indicator that candidate $0$ beats all five opponents is
\[
 \prod_{j=1}^{5}\frac{1+X_j}{2}.
\]
Expanding its expectation leaves the constant term, the
$\binom{5}{2}=10$ second moments, and the $\binom{5}{4}=5$ fourth moments;
the odd terms vanish.  This gives~\eqref{eq:w6-sign}.  Similarly, almost surely,
\[
 \ind_{\{X_{1}=\cdots=X_{4}=-1\}}
 =\prod_{j=1}^{4}\frac{1-X_{j}}{2}.
\]
Its expectation contains one constant term, six second moments, and one fourth
moment, which proves~\eqref{eq:i64-sign}.  The same expansion with two factors
gives~\eqref{eq:i62-sign}.  Condorcet-winner events for distinct
candidates are disjoint and have equal probability.  Their union has
probability $6W_6$, proving~\eqref{eq:l6-w6}.
Substitution of~\eqref{eq:i62-sign} and~\eqref{eq:i64-sign} into
\eqref{eq:w6-sign} and~\eqref{eq:l6-w6} gives the direct reduction.
\end{proof}

\section{Loss probabilities for selected opponents}
\label{sec:chamber}

Proposition~\ref{prop:sign-reduction} reduces the final answer to a computation of $I_{6,2}$
and $I_{6,4}$.  This section puts both probabilities into one form.  The
construction applies to any number $K\geq3$ of candidates; for the main
computation we use $K=6$, while for the checks in Section~\ref{sec:checks} other
values of $K$ are employed.  Extending the notation of
Proposition~\ref{prop:sign-reduction}, write
\[
 I_{K,r}=\Pr(X_1=\cdots=X_r=-1)
\]
for the probability that candidate $0$ loses to $r$ specified opponents in an
election with $K$ candidates.  Fix $1\leq r\leq d=K-1$ and retain only
whether candidate $0$ is above each of opponents $1,\ldots,r$.  For
$A\subseteq[r]$, define
\begin{equation}
 z_A=\sum_{B\subseteq\{r+1,\ldots,d\}}q_{A\cup B}.
 \label{eq:z-aggregation}
\end{equation}
Thus $z_A$ is the total frequency of rankings in which the selected opponents
below candidate $0$ are precisely those in $A$.

For example, when $r=2$ the four coordinates are
$z_\varnothing,z_{\{1\}},z_{\{2\}},z_{\{1,2\}}$.  Losing to both selected
opponents is expressed, apart from ties, by
\[
 z_{\{1\}}+z_{\{1,2\}}\leq\frac12,
 \qquad
 z_{\{2\}}+z_{\{1,2\}}\leq\frac12.
\]

\begin{proposition}[Dirichlet parameters after retaining $r$ opponents]
\label{prop:retained-dirichlet}
In an election with $K$ candidates, the vector $(z_A)_{A\subseteq[r]}$ has a
Dirichlet distribution with parameters
\begin{equation}
 \beta_A^{(r)}=
 \sum_{b=0}^{d-r}\binom{d-r}{b}(|A|+b)!(d-|A|-b)!
 =\frac{K!}{(r+1)!}|A|!(r-|A|)!.
 \label{eq:beta-general}
\end{equation}
The notation leaves the dependence on $K$ implicit; the value of $K$ is
always clear from the context.
\end{proposition}

\begin{proof}
Equation~\eqref{eq:z-aggregation} combines Dirichlet coordinates, so its
parameter is the sum of their parameters from
Proposition~\ref{prop:grouped}.  If $b$ of the ignored opponents lie below
candidate $0$, there are $\binom{d-r}{b}$ choices for them and the original
parameter is $(|A|+b)!(d-|A|-b)!$.  Summing over $b$ gives
the first expression in~\eqref{eq:beta-general}.  For the second expression,
fix the induced ranking of candidate $0$ and the $r$ retained opponents.  It
has $K!/(r+1)!$ extensions to a ranking of all $K$ candidates.  Exactly
$|A|!(r-|A|)!$ induced rankings place the opponents in $A$, and no others,
below candidate $0$.
\end{proof}

Table~\ref{tab:beta} lists every parameter needed for six candidates.  For
example, retaining two opponents gives four coordinates with parameters
$240,120,120,240$.  Retaining four opponents gives 16 coordinates.  For five
candidates and four retained opponents, the same formula gives the parameters
$24,6,4,6,24$ used in Section~\ref{sec:k5check}.

\begin{table}[ht]
\centering
\caption{Dirichlet parameters for six candidates after retaining $r$
pairwise comparisons.  The last column counts subsets $A\subseteq[r]$ of the
stated size.}
\label{tab:beta}
\begin{tabular}{rrrr}
\toprule
$r$ & $|A|$ & $\beta_A^{(r)}$ & number of coordinates\\
\midrule
2 & 0 & 240 & 1\\
2 & 1 & 120 & 2\\
2 & 2 & 240 & 1\\
\midrule
4 & 0 & 144 & 1\\
4 & 1 & 36  & 4\\
4 & 2 & 24  & 6\\
4 & 3 & 36  & 4\\
4 & 4 & 144 & 1\\
\bottomrule
\end{tabular}
\end{table}

Apart from probability-zero pairwise ties, candidate $0$ loses to all $r$
selected opponents if and only if the aggregated frequencies belong to
\begin{equation}
 P_r=\left\{
 z_A\geq0,\quad
 \sum_{A\subseteq[r]}z_A=1,\quad
 \sum_{A\ni j}z_A\leq\frac12\quad(1\leq j\leq r)
 \right\}.
 \label{eq:polytope}
\end{equation}
The inequality indexed by $j$ states that at most half of the voters rank
candidate $0$ above opponent $j$.  The difference between strict losses and
the weak inequalities defining $P_r$ is contained in the hyperplanes on which
a retained margin is zero.  Each such hyperplane has Dirichlet measure zero.

The parameters in Proposition~\ref{prop:retained-dirichlet} sum to $K!$.
The Dirichlet density therefore gives
\begin{equation}
 I_{K,r}
 =\frac{(K!-1)!}{\prod_{A\subseteq[r]}(\beta_A^{(r)}-1)!}
  \int_{P_r}\prod_{A\subseteq[r]}z_A^{\beta_A^{(r)}-1}\,dz.
 \label{eq:dirichlet-integral}
\end{equation}
Here $dz$ is the coordinate measure obtained by eliminating one coordinate
from $\sum_Az_A=1$.  The region has dimension $2^r-1$, and the monomial has
degree $K!-2^r$; the two numbers sum to $K!-1$.  For six candidates the sum
is 719 for both values of $r$.

The exponents in~\eqref{eq:dirichlet-integral} also follow from
Sch\"urmann's finite-electorate counting argument \cite[Sec.~4]{Schuermann2013}.
If $m$ voters choose among the $\beta$ ranking types in a group, their
anonymous count vector has $\binom{m+\beta-1}{\beta-1}$ possible values.
As a polynomial in $m$, this count has leading term $m^{\beta-1}/(\beta-1)!$.
For an electorate of size $n$, substituting $m=nz_A$ and
$\beta=\beta_A^{(r)}$ in each group gives a product of leading terms
proportional to the monomial in~\eqref{eq:dirichlet-integral}.

\section{Repeated columns and the truncated power}
\label{sec:truncated-power}

Take $K=6$ and fix $r\in\{2,4\}$; Section~\ref{sec:k5check} states the
changes for the five-candidate check.  Index the coordinates of $\R^{r+1}$ by
$0,1,\ldots,r$, and let $e_0,e_1,\ldots,e_r$ be its standard basis.
For $A\subseteq[r]$, define the column
\[
 a_A=(1,\ind_{1\in A},\ldots,\ind_{r\in A})^T\in\R^{r+1}.
\]
Take $\beta_A^{(r)}$ copies of $a_A$ and add the $r$ slack columns
$e_1,\ldots,e_r$.  The nonnegative variable attached to $e_j$ records the
unused amount in the $j$th inequality of~\eqref{eq:polytope}.  Denote the
resulting matrix by $M_r$.  It has $r+1$ rows, $720+r$ columns, and
$2^r+r$ distinct column vectors.  We call each distinct vector a \emph{column
type} and each individual copy an \emph{actual column}.  Put
\[
 x_r=\left(1,\frac12,\ldots,\frac12\right)^T\in\R^{r+1}.
\]

Write $\R_+=[0,\infty)$.  For a full-row-rank $k\times n$ matrix $M$ satisfying
$\ker(M)\cap\R_+^n=\{0\}$, the multivariate truncated power is the distribution
$T(\,\cdot\mid M)$ defined by
\begin{equation}
 \int_{\R^k}T(x\mid M)\varphi(x)\,dx
 =\int_{\R_+^n}\varphi(Mu)\,du,
 \label{eq:truncated-definition}
\end{equation}
for compactly supported smooth test functions $\varphi$.  This normalization
fixes the determinant factors in the formula below.  The matrix $M_r$ meets
both assumptions: $a_\varnothing=e_0$ and the slack columns are
$e_1,\ldots,e_r$, while $(1,\ldots,1)$ has positive scalar product with every
column.  For $M_r$, the proof below supplies a continuous density on the
half-space where the first coordinate is positive.  Pointwise values of
$T(\,\cdot\mid M_r)$ refer to this representative.

\begin{proposition}[Repeated-column identity]
\label{prop:repeated}
For $r=2$ and $r=4$,
\begin{equation}
 I_{6,r}=719!\,T(x_r\mid M_r).
 \label{eq:i6r-truncated}
\end{equation}
\end{proposition}

\begin{proof}
For each $A$, sum the $\beta_A^{(r)}$ nonnegative variables attached to the
copies of $a_A$.  The pushforward of Lebesgue measure under this sum has
density
$z_A^{\beta_A^{(r)}-1}/(\beta_A^{(r)}-1)!$.  Write a general target as
$(x_0,h_1,\ldots,h_r)$ and put $h=(h_1,\ldots,h_r)$.  Eliminating
$z_\varnothing$ from the first row and then solving the remaining rows for the
slack variables is a triangular change of coordinates with determinant one.
It therefore introduces no additional Jacobian factor.

Let $Z=(Z_A)_{A\subseteq[r]}$ have the Dirichlet distribution in
Proposition~\ref{prop:retained-dirichlet}.  For $x_0>0$, make the change of
variables $z_A=x_0w_A$ and recognize the Dirichlet density of $Z$.  This
gives, for almost every target,
\[
 719!\,T((x_0,h)\mid M_r)
 =x_0^{719}\Pr\left(
    \sum_{A\ni j}Z_A\leq\frac{h_j}{x_0}
    \text{ for }1\leq j\leq r
  \right).
\]
The probability on the right is continuous in its thresholds because the
Dirichlet distribution assigns measure zero to each threshold hyperplane.
The right-hand side is therefore the asserted continuous representative of
the distribution.  At $x_r=(1,1/2,\ldots,1/2)$, it also gives
\[
 T(x_r\mid M_r)
 =\frac{1}{\prod_A(\beta_A^{(r)}-1)!}
  \int_{P_r}\prod_Az_A^{\beta_A^{(r)}-1}\,dz.
\]
Comparison with~\eqref{eq:dirichlet-integral} proves the identity.
\end{proof}

The degree of $T(\,\cdot\mid M_r)$ is
$(720+r)-(r+1)=719$ for either value of $r$.  The main computation uses the
$5\times724$ matrix $M_4$.  The independent exact check in
Section~\ref{sec:checks} uses the $3\times722$ matrix $M_2$ and therefore tests
the same degree-719 formula on a much smaller set of column types.

\section{Vertex formula and modular evaluator}
\label{sec:vertex}

The computation uses the basis-expansion method for multivariate truncated
powers from \cite[Theorem~3.1]{Xu2011}.  We rederive the expansion together
with its sign.  The orientation of the denominator factors matters here
because the degree 719 is odd, so reversing the factors changes the sign of
every term.  The orientation derived below follows from the exponential
convention in equation~(3.4) of \cite{Xu2011}; it is the reverse of the
factors printed in Theorem~3.1 there.

Fix $r\in\{2,4\}$ and abbreviate $M=M_r$ and $x=x_r$.  Assign an
auxiliary scalar $c_y$ to every actual column $y$ of $M$.  For an invertible
set $Y$ of $r+1$ actual columns, define
\[
 \theta_Y=Y^{-T}c_Y,
\]
so that $\theta_Y\mathbin{\cdot}y=c_y$ for $y\in Y$.
Write $\cone(Y)$ for the set of all nonnegative linear combinations of the
columns in $Y$.  Thus $\chi_{\cone(Y)}(x)$ is one when $x$ belongs to this cone
and zero otherwise.

Let $E_c(\,\cdot\mid M)$ denote the exponential truncated power.  It is
obtained by inserting the weight $\exp(-\sum_yc_yu_y)$ on the right of
\eqref{eq:truncated-definition}.  Write $L_y(z)=z\cdot y+c_y$, indexing repeated columns separately.
The Laplace transform of $E_c$ is $\prod_{y\in M}L_y^{-1}$.
Xu \cite[Lemma~3.1]{Xu2011} attributes its basis decomposition to
Ron \cite{Ron1988}.  We derive the coefficients for the convention above.

Take generic $c$.  If a spanning subfamily $S$ is dependent, choose a
minimally dependent subset $C\subseteq S$ with relation
$\sum_{y\in C}\lambda_y y=0$.  Every $\lambda_y$ is nonzero, and
$\delta=\sum_{y\in C}\lambda_y c_y\ne0$ by genericity.  Since
$\sum_{y\in C}\lambda_y L_y=\delta$,
\[
 \prod_{w\in S}L_w^{-1}
 =\frac{1}{\delta}\sum_{y\in C}\lambda_y
     \prod_{w\in S\setminus\{y\}}L_w^{-1}.
\]
Each deletion preserves the span.  Iterating from $S=M$ therefore gives
an expansion in products $\prod_{y\in Y}L_y^{-1}$ over bases $Y$.
To find the coefficient of a given basis $Y$, multiply the expansion by
$\prod_{y\in M}L_y$ and set $z=-\theta_Y$.  Every other basis omits at
least one column of $Y$, so its term vanishes.  The remaining term gives
the coefficient $\prod_{w\notin Y}(c_w-\theta_Y\cdot w)^{-1}$.
Clearing denominators extends the identity to every $c$ for which these
factors are defined.  On each basis cone, the change of variables $x=Yu$
gives the inverse transform of $\prod_{y\in Y}L_y^{-1}$.  Summing over
the bases gives, on chamber interiors,
\[
 E_c(x\mid M)=
 \sum_Y
 \frac{e^{-\theta_Y\cdot x}}
 {|\det Y|\prod_{y\notin Y}(c_y-\theta_Y\cdot y)}
 \chi_{\cone(Y)}(x),
\]
when the displayed denominators are nonzero.  The sign is already forced by
the one-dimensional case.  For $M=(1,1)$ and $x>0$, the definition gives
\[
 E_c(x\mid(1,1))
 =\int_0^x e^{-c_1u-c_2(x-u)}\,du
 =\frac{e^{-c_1x}-e^{-c_2x}}{c_2-c_1}.
\]
The factors $c_y-\theta_Y\cdot y$ produce this expression; the factors printed
in \cite[Lemma~3.1 and Theorem~3.1]{Xu2011} produce its negative.

The basis cones subdivide the target space into regions on each of which the
truncated power is given by one polynomial.  These regions are called
polynomial chambers.

\begin{proposition}[Basis formula used by the evaluator]
\label{prop:vertex-formula}
Let the auxiliary values $c_y$ be such that all denominators below are
nonzero.  For every $x$ with positive first coordinate in the interior of a
polynomial chamber,
\begin{equation}
 719!\,T(x\mid M)=
 \sum_Y
 \frac{(-\theta_Y\mathbin{\cdot}x)^{719}}
 {|\det Y|\prod_{y\notin Y}(c_y-\theta_Y\mathbin{\cdot}y)}
 \chi_{\cone(Y)}(x),
 \label{eq:vertex-formula}
\end{equation}
where the sum ranges over invertible $(r+1)$-column subsets $Y$ of the actual
$(720+r)$-column matrix $M=M_r$.
\end{proposition}

\begin{proof}
Replace $c$ by $\rho c$ in the corrected exponential decomposition.  Then
$\theta_Y$ becomes $\rho\theta_Y$, while the 719 nonbasis factors in the denominator give an overall factor of
$\rho^{-719}$.  Thus
\[
 E_{\rho c}(x\mid M)=\rho^{-719}
 \sum_Y
 \frac{e^{-\rho\theta_Y\cdot x}}
 {|\det Y|\prod_{y\notin Y}(c_y-\theta_Y\cdot y)}
 \chi_{\cone(Y)}(x).
\]
On the interior of a fixed polynomial chamber, the defining fiber integral is
analytic at $\rho=0$ and its constant term is $T(x\mid M)$.  The negative
Laurent coefficients on the right therefore cancel after summation.  The
constant term comes from degree 719 in each exponential and equals
\[
 \frac{1}{719!}
 \sum_Y
 \frac{(-\theta_Y\cdot x)^{719}}
 {|\det Y|\prod_{y\notin Y}(c_y-\theta_Y\cdot y)}
 \chi_{\cone(Y)}(x).
\]
Multiplication by $719!$ gives~\eqref{eq:vertex-formula} on the chamber
interior.  The passage to the boundary target $x_r$ is described next.
\end{proof}

Because 719 is odd, reversing only the nonbasis factors changes the sign of
every contribution.  The equivalent positive-numerator form is
\[
 \frac{(\theta_Y\cdot x)^{719}}
 {|\det Y|\prod_{y\notin Y}(\theta_Y\cdot y-c_y)}.
\]
The evaluators for $r=2$ and $r=4$ implement~\eqref{eq:vertex-formula}.

The target $x_r$ lies on boundaries between polynomial chambers.  Each
evaluator selects a side lexicographically.  If a component
of $Y^{-1}x_r$ is zero, the
first nonzero entry in the corresponding row of $Y^{-1}$ determines its sign.
Equivalently, the cone test is applied to
\[
 x_{r,\epsilon}=x_r+\epsilon e_0+\epsilon^2e_1+
 \cdots+\epsilon^{r+1}e_r
\]
for sufficiently small positive $\epsilon$, while the contribution itself is
evaluated at $x_r$.  For the chosen perturbation order, we call an
$(r+1)$-column basis active when $x_{r,\epsilon}$ lies in its cone.
For $r=4$, Section~\ref{sec:checks} reports two other coordinate orders that
give the same residue with different active-basis sets.

This one-sided evaluation gives the value at the boundary, not a nearby
probability.  Proposition~\ref{prop:repeated} gives a continuous representative
of $T$ at $x_r$.  The chamber polynomial selected using $x_{r,\epsilon}$, but
evaluated at $x_r$, is its limit as $\epsilon\downarrow0$.  By
Proposition~\ref{prop:repeated}, the right-hand side of
\eqref{eq:vertex-formula}, restricted to the active bases and evaluated at
$x_r$, therefore equals $I_{6,r}$.

\subsection{Finite computation performed for one prime}
\label{sec:algorithm}

The main computation uses $r=4$.
Repeated copies of one column type cannot occur twice in an invertible basis.
Consequently, the evaluator first enumerates five-element subsets of the 20
column types and then expands each active type basis over its actual columns.
A \emph{duplicate-basis choice} selects one actual column from every type in
an active basis.
For each prime $p$, the finite calculation is:

\begin{enumerate}
\item Construct the 16 columns $a_A$ with multiplicities $\beta_A^{(4)}$ and the
four slack columns with multiplicity one.
\item Enumerate all five-type subsets.  Compute their determinants and
adjugates over the integers, discard singular subsets, and apply the
lexicographic cone test over the rationals.
\item Assign one deterministic auxiliary value in $\F_p$ to each of the 724
actual columns.  The main runs use seed 1.  Abort if a denominator in an
evaluated active term of~\eqref{eq:vertex-formula} is zero.
\item For each selection of one actual column from every type in an active
basis, compute $\theta_Y$, the numerator, and all 719 nonbasis factors in
$\F_p$, then add the contribution to the residue.
\item Sum the contributions of all active bases and save the resulting residue
modulo $p$.
\end{enumerate}

This enumeration covers every active actual-column basis once.  The cone
test depends only on column types, whereas the auxiliary values and the basis
contribution depend on the selected actual copies.  Table~\ref{tab:matrix-audit}
reports the resulting exact counts.  The $42{,}802{,}670{,}736$ figure counts
duplicate-basis choices evaluated for each reconstruction prime; it is not
the number of type bases.

Only the bases active in the selected polynomial chamber enter the sum.  The
following lemma states that the saved residue is the reduction of the
rational value $I_{6,r}$; the abort rule in step 3 enforces its hypothesis.
Its proof uses the denominator bound of Lemma~\ref{lem:denominator}, whose
proof is independent of this section.

\begin{lemma}[Correctness of the modular evaluation]
\label{lem:modular}
Let $p\geq5$ be prime and let $c\in\F_p^{720+r}$ assign an auxiliary value
to each actual column so that no denominator of an active term
of~\eqref{eq:vertex-formula} at $x_r$ vanishes in $\F_p$.  Then the residue
computed in steps 3--5 is the reduction of $I_{6,r}$ modulo $p$.
\end{lemma}

\begin{proof}
Write the sum of the active terms at $x_r$ as $\sum_YN_Y(c)/D_Y(c)$, where
$N_Y$ and $D_Y$ are polynomials in the auxiliary values and
$D_Y=|\det Y|\prod_{y\notin Y}(c_y-\theta_Y\mathbin{\cdot}y)$.  The active
set is determined by the cone test and does not depend on $c$.  Each factor
$c_y-\theta_Y\mathbin{\cdot}y$ is linear in $c_y$ with coefficient one, so
the nonbasis factors for every invertible basis are simultaneously nonzero
on a dense open set of real assignments. On this set the sum over active
bases equals $I_{6,r}$ by Proposition~\ref{prop:vertex-formula} and the
boundary convention above. Clearing the active denominators gives an
equality of polynomials on a dense open set, hence the polynomial identity
\[
 \sum_YN_Y\prod_{Y'\neq Y}D_{Y'}=I_{6,r}\prod_YD_Y.
\]
Every basis determinant is $\pm1$, $\pm2$, or $\pm3$, so the entries of
$\theta_Y=Y^{-T}c_Y$ have denominators dividing 6, the entries of $x_r$ have
denominator dividing 2, and the denominator of $I_{6,r}$ divides $12^{719}$
by Lemma~\ref{lem:denominator}.  Both sides of the identity therefore have
coefficients in $\mathbb{Z}[1/6]$, so the identity may be reduced
coefficientwise modulo $p$ and holds in $\F_p[c]$.  Evaluating at the given
assignment and dividing by the nonzero values $D_Y(c)$ proves the lemma.
\end{proof}

\section{Denominator bound and rational reconstruction}
\label{sec:reconstruction}

The auxiliary values used in Proposition~\ref{prop:vertex-formula} are a
computational device and do not control the rational denominator.  The required
bound comes directly from the Dirichlet polytope.  Denominators of rational
polytope volumes can be large in general \cite{Lawrence1991}; the special
integer matrices here give a simple common bound.

\begin{lemma}[Denominator bound]
\label{lem:denominator}
For $r=2$ and $r=4$, the reduced denominator of $I_{6,r}$ divides
\[
 Q=12^{719}=2^{1438}3^{719}.
\]
\end{lemma}

\begin{proof}
Introduce $r$ nonnegative slack variables and write~\eqref{eq:polytope} as
\begin{equation}
 \sum_Az_A=1,
 \qquad
 \sum_{A\ni j}z_A+s_j=\frac12
 \quad(1\leq j\leq r).
 \label{eq:slack-system}
\end{equation}
For $r=2$, all 16 nonsingular bases of the six column types have determinant
of absolute value one.  For $r=4$, the audit visits all
$\binom{20}{5}=15{,}504$ five-type subsets; its 8,528 nonsingular bases have
$|\det B|\in\{1,2,3\}$.  These determinant counts were computed by exact
integer elimination in the audit program distributed with the paper.  Every
vertex of $P_r$ is obtained by setting all but $r+1$
variables to zero and solving one of these nonsingular square systems.  Since
the right-hand side of~\eqref{eq:slack-system} is half-integral, Cramer's rule
shows that each resulting coordinate has denominator dividing one of $2,4,6$.
Hence all vertex coordinates belong to $(1/12)\mathbb{Z}$ for both values of
$r$.

Put $d_r=2^r-1$, the dimension of $P_r$.  Triangulate $P_r$ without introducing
new vertices.  For example, a pulling triangulation is obtained recursively by
coning a chosen vertex over triangulations of the facets that do not contain
it.  On a simplex with vertices
$v_0,\ldots,v_{d_r}$, write
\[
 z=\sum_{i=0}^{d_r}\lambda_iv_i.
\]
In the coordinate chart used for $dz$ in~\eqref{eq:dirichlet-integral}, the
affine Jacobian has denominator dividing $12^{d_r}$.  Substitution into the
degree-$(720-2^r)$ monomial contributes a denominator dividing
$12^{720-2^r}$ through products of vertex coordinates.

It remains to check that integration and normalization introduce no further
denominators.  Put $\kappa_A=\beta_A^{(r)}-1$.  Apart from the
vertex-coordinate product already accounted for, a term in the multinomial
expansion has coefficient
\[
 \prod_A\frac{\kappa_A!}{\prod_i\gamma_{A,i}!},
 \qquad
 \sum_i\gamma_{A,i}=\kappa_A.
\]
If $\Gamma_i=\sum_A\gamma_{A,i}$, its barycentric integral is
\[
 \frac{\prod_i\Gamma_i!}{719!}.
\]
Multiplication by the Dirichlet normalization
$719!/\prod_A\kappa_A!$ leaves
\[
 \prod_i\frac{\Gamma_i!}{\prod_A\gamma_{A,i}!},
\]
which is a product of integer multinomial coefficients.  Hence the normalized
integral introduces no denominator beyond those already charged to the
Jacobian and the vertex-coordinate products.  Its denominator therefore divides
$12^{d_r+720-2^r}=12^{719}$, and the same common bound holds after summing the
simplices.
\end{proof}

\begin{remark}
\label{rem:denominator-general}
The polytope $P_r$, its vertices, and the determinant data above do not
depend on the number of candidates; only the exponents $\beta_A^{(r)}-1$ do.
For $r\in\{2,4\}$, the proof therefore applies to any $K$ and bounds the
reduced denominator of $I_{K,r}$ by $12^{K!-1}$, since the exponent
$d_r+K!-2^r$ equals $K!-1$.  The five-candidate check in
Section~\ref{sec:k5check} uses the case $K=5$, $r=4$, with bound $12^{119}$.
\end{remark}

\begin{table}[ht]
\centering
\caption{Exact matrix counts for the six-candidate cases $r=2$ and $r=4$
under the lexicographic perturbation.  A duplicate-basis choice selects one
actual column from every type in an active basis.}
\label{tab:matrix-audit}
\begin{tabular}{lrr}
\toprule
quantity & $r=2$ & $r=4$\\
\midrule
column types & 6 & 20\\
total Dirichlet multiplicity & 720 & 720\\
nonsingular type bases & 16 & 8,528\\
$|\det B|=1,2,3$ & 16; 0; 0 & 8,064; 448; 16\\
active type bases & 6 & 816\\
active duplicate-basis choices & 10,483,440 & 42,802,670,736\\
\bottomrule
\end{tabular}
\end{table}

For 43 distinct 61-bit primes, the modular evaluator produced residues
$r_i\equiv I_{6,4}\pmod{p_i}$.  Here a rational is reduced modulo $p_i$ by
multiplying its numerator by the inverse of its denominator.  The primes do not
divide $Q$.  The Chinese remainder theorem gives a residue $R$ modulo
\[
 \mathcal{M}=\prod_{i=1}^{43}p_i.
\]
The reconstruction data show that $\mathcal{M}$ has 790 decimal
digits, while $Q$ has 776; in particular, $\mathcal{M}>Q$.

The Dirichlet density is positive in the relative interior of the
retained-frequency simplex.  Concentrating positive mass near $z_\varnothing$
makes all four loss inequalities strict, while concentrating it near
$z_{[4]}$ violates them.  Both conditions contain relative-open sets, so
$0<I_{6,4}<1$.

Every divisor of $Q$ has the form
\[
 b=2^e3^f,
 \qquad 0\leq e\leq1438,\quad 0\leq f\leq719.
\]
The verifier tests all $1439\cdot720=1{,}036{,}080$ such values.  For each
$b$, it computes the least nonnegative residue
\[
 a\equiv Rb\pmod{\mathcal{M}}
\]
and retains the pair when $0<a<b$ and $\gcd(a,b)=1$.  Exactly one pair remains.
Its denominator is
\[
 b_\star=2^{1065}3^{273}.
\]

The inequality $\mathcal{M}>Q$ also proves uniqueness without a balanced rational
reconstruction bound.  If two numbers in $(0,1)$ have denominators dividing
$Q$, multiplication by $Q$ writes them as $u/Q$ and $u'/Q$ with
$0<u,u'<Q$.  Equality of their residues modulo $\mathcal{M}$ implies
$u\equiv u'\pmod{\mathcal{M}}$.  Since $|u-u'|<Q<\mathcal{M}$, the two
integers are equal.

\section{Exact result and independent checks}
\label{sec:checks}

\subsection{Independent calculation for two opponents}

The $r=2$ instance of the matrix calculation has the same degree 719 as the
main computation.  It is small enough to evaluate quickly, and it also
has an exact expression obtained by a different method.  We derive that
expression first and then compare the two answers.

Let $G_S$, $S\subseteq[5]$, be independent gamma variables with shape
$\alpha_S$ and scale one; a shape-$a$ variable has density
$g^{a-1}e^{-g}/\Gamma(a)$ for $g>0$.  By the gamma representation of a
Dirichlet vector \cite[Sec.~XI.4, Thm.~4.1]{Devroye1986}, normalizing these
variables by their sum produces the grouped vector from
Proposition~\ref{prop:grouped}.  Define
\[
 U_j=\sum_{S\ni j}G_S-\sum_{S\not\ni j}G_S.
\]
Normalization divides every $U_j$ by the same positive random variable, so
$\sgn(U_j)=X_j$.

Group the subsets by their intersection with $\{1,2\}$ and put
\[
 A=\!\!\sum_{S\cap\{1,2\}=\varnothing}\!\!G_S,\qquad
 B=\!\!\sum_{S\cap\{1,2\}=\{1\}}\!\!G_S,\qquad
 C=\!\!\sum_{S\cap\{1,2\}=\{2\}}\!\!G_S,\qquad
 D=\!\!\sum_{S\cap\{1,2\}=\{1,2\}}\!\!G_S.
\]
Sums of independent gamma variables with scale one are gamma variables with
the summed shapes.  The four shapes are the aggregated parameters
$240,120,120,240$ of Table~\ref{tab:beta}, so this calculation and the matrix
calculation start from the same aggregated distribution.  In this notation,
\[
 U_1=(D-A)+(B-C),
 \qquad
 U_2=(D-A)-(B-C).
\]
The differences $V=D-A$ and $W=B-C$ are independent and symmetric about zero,
and
\[
 U_1U_2=V^2-W^2.
\]
Ties have probability zero, so $X_1X_2=\sgn(V^2-W^2)$ almost surely, and
\begin{equation}
 s_2=\Pr(|V|>|W|)-\Pr(|V|<|W|)=2\Pr(|V|>|W|)-1.
 \label{eq:s2-vw}
\end{equation}
The distribution of a difference of two independent gamma variables with a
common integer shape is elementary.

\begin{lemma}[Gamma-difference density and tail]
\label{lem:gamma-difference}
Let $Z=G-G'$, where $G$ and $G'$ are independent gamma variables with integer
shape $n\geq1$ and scale one.  Then $Z$ has the symmetric density
$f_n(z)=e^{-|z|}P_n(|z|)$, where
\[
 P_n(x)=\sum_{m=0}^{n-1}p_{n,m}x^m,
 \qquad
 p_{n,m}=\binom{n-1}{m}\frac{(2n-2-m)!}{((n-1)!)^2\,2^{2n-1-m}},
\]
and for $x\geq0$ the tail is
\[
 \int_x^\infty f_n(y)\,dy=e^{-x}R_n(x),
 \qquad
 R_n(x)=\sum_{m=0}^{n-1}p_{n,m}\,m!\sum_{j=0}^m\frac{x^j}{j!}.
\]
\end{lemma}

\begin{proof}
For $x\geq0$, the convolution of the two gamma densities gives
\[
 f_n(x)=\frac{e^{-x}}{((n-1)!)^2}\int_0^\infty e^{-2y}(x+y)^{n-1}y^{n-1}\,dy.
\]
Expanding $(x+y)^{n-1}$ by the binomial theorem and using
$\int_0^\infty e^{-2y}y^k\,dy=k!/2^{k+1}$ gives the stated coefficients
$p_{n,m}$.  The density is symmetric because $-Z$ has the same distribution
as $Z$.  The tail formula follows by applying the identity
\[
 \int_x^\infty e^{-y}y^m\,dy=e^{-x}\,m!\sum_{j=0}^m\frac{x^j}{j!}
\]
to each monomial of $P_n$.
\end{proof}

\begin{lemma}[Exact two-contest correlation]
\label{lem:s2}
Write $P_{240}(x)=\sum_{i=0}^{239}a_ix^i$ and
$R_{120}(x)=\sum_{j=0}^{119}b_jx^j$ with the coefficients of
Lemma~\ref{lem:gamma-difference}.  For six candidates,
\begin{equation}
 s_2
 =1-8\sum_{i=0}^{239}\sum_{j=0}^{119}a_ib_j\,\frac{(i+j)!}{2^{i+j+1}}
 =0.2166594043640789861615258950435885089\ldots .
 \label{eq:s2-finite-sum}
\end{equation}
In particular, $s_2$ is rational, with reduced denominator $2^{701}$.
\end{lemma}

\begin{proof}
By Lemma~\ref{lem:gamma-difference}, $|V|$ has density $2f_{240}(x)$ on
$x>0$, and $\Pr(|W|<x)=1-2e^{-x}R_{120}(x)$.  By independence,
\[
 \Pr(|V|>|W|)
 =\int_0^\infty 2f_{240}(x)\bigl(1-2e^{-x}R_{120}(x)\bigr)\,dx
 =1-4\int_0^\infty e^{-2x}P_{240}(x)R_{120}(x)\,dx,
\]
and~\eqref{eq:s2-vw} gives
\[
 s_2=1-8\int_0^\infty e^{-2x}P_{240}(x)R_{120}(x)\,dx.
\]
The integrand is $e^{-2x}$ times a polynomial with rational coefficients.
Termwise integration with $\int_0^\infty e^{-2x}x^{i+j}\,dx=(i+j)!/2^{i+j+1}$
gives the finite sum in~\eqref{eq:s2-finite-sum}.  Exact rational evaluation
of that sum gives the stated decimal and the reduced denominator $2^{701}$.
\end{proof}

By~\eqref{eq:i62-sign}, the lemma gives
\[
 I_{6,2}=\frac{1+s_2}{4}
 =0.3041648510910197465403814737608971272\ldots .
\]
The $3\times722$ evaluator independently computes this number from
Proposition~\ref{prop:vertex-formula}.  Its residues for the 43 reconstruction
primes and the three primes excluded from reconstruction all equal the
reductions of the rational number above, giving 46 matches in 46 comparisons.
The denominator of $I_{6,2}$ is $2^{703}$, within the common bound of
Lemma~\ref{lem:denominator}.  This comparison tests the
repeated-column identity, the cone selection, the sign convention, the
degree-719 products, and rational reconstruction without using the
four-opponent result.

\subsection{Four-opponent result and final probability}

The reconstructed four-opponent loss probability is
\[
 I_{6,4}
 =0.14986984945798198244400203828765705461257507984012\ldots .
\]
Combining this value with Lemma~\ref{lem:s2} and
Proposition~\ref{prop:sign-reduction} gives
\begin{align*}
 s_4
 &=0.09796116514323780213487724234098182017946449639123\ldots,\\
 W_6
 &=0.11426249591740558975905141131689981844584011824085\ldots,\\
 L_6
 &=0.31442502449556646144569153209860108932495929055485\ldots.
\end{align*}
The exact numerator and denominator of $I_{6,4}$ and $L_6$ appear in
Appendix~\ref{app:fractions}.

\begin{proof}[Proof of Theorem~\ref{thm:main}]
Proposition~\ref{prop:repeated} converts the four-opponent loss probability
into the truncated power evaluated through
Proposition~\ref{prop:vertex-formula} and Lemma~\ref{lem:modular}.  The 43
saved residues determine at most one rational with denominator dividing
$12^{719}$, by Lemma~\ref{lem:denominator} and the inequality
$\mathcal{M}>12^{719}$.
The exhaustive denominator search finds the fraction in
Appendix~\ref{app:fractions}, and that fraction matches every reconstruction
residue.  Lemma~\ref{lem:s2} gives $s_2$ as an exact rational.  Substitution in
\eqref{eq:i64-sign}--\eqref{eq:l6-w6} gives the recorded fraction $C/D$.
\end{proof}

Table~\ref{tab:verification} summarizes the inexpensive exact checks.  The
43/43 line checks the saved outputs of the expensive evaluator; it does not
recompute those outputs.

\begin{table}[ht]
\centering
\caption{Exact verification results.  The three excluded primes are disjoint
from the 43-prime reconstruction set.  The five-candidate check is described
in Section~\ref{sec:k5check}.}
\label{tab:verification}
\begin{tabular}{lr}
\toprule
check & result\\
\midrule
four-opponent reconstruction residues matched & 43/43\\
four-opponent excluded-prime residues matched & 3/3\\
two-opponent evaluator residues matched & 46/46\\
five-candidate evaluator residues matched & 9/9\\
digits in $\mathcal{M}$ & 790\\
digits in $12^{719}$ & 776\\
admissible reduced rationals found & 1\\
denominator of $I_{6,4}$ & $2^{1065}3^{273}$\\
\bottomrule
\end{tabular}
\end{table}

The excluded-prime computations in Table~\ref{tab:holdouts} were completed
after the rational number had been fixed from the 43-prime reconstruction.
Their residues were not used to choose its numerator or denominator.

\begin{table}[ht]
\centering
\caption{Residues from three full evaluator runs excluded from rational
reconstruction.  Each predicted residue is obtained by reducing the fixed
fraction for $I_{6,4}$ modulo the indicated prime.}
\label{tab:holdouts}
\begin{tabular}{rrr}
\toprule
prime & computed residue & predicted residue\\
\midrule
2305843009213692043 & 2156640669113681045 & 2156640669113681045\\
2305843009213692083 &  356337943400741623 &  356337943400741623\\
2305843009213692089 & 1006527474345868267 & 1006527474345868267\\
\bottomrule
\end{tabular}
\end{table}

The target $x_4$ is on cone boundaries, so the active type bases depend on the
perturbation order.  Table~\ref{tab:perturbations} compares three orders for the
first reconstruction prime and repeats the lexicographic order with a second
auxiliary seed.  The reverse and slack-first runs use 1,256 active type bases
rather than 816, but both give the same residue.  The seed-2 run has the same
active bases as the seed-1 run and agrees for a second auxiliary assignment.

\begin{table}[ht]
\centering
\caption{Full evaluations of the first reconstruction prime
$p=2305843009213693951$ under three boundary perturbations and two auxiliary
seeds.  The duplicate-basis choices column counts the actual five-column
bases evaluated by each run.}
\label{tab:perturbations}
\begin{tabular}{lrrr}
\toprule
configuration & active type bases & duplicate-basis choices & residue\\
\midrule
lexicographic, seed 1 & 816 & 42,802,670,736 & 327562190149087699\\
lexicographic, seed 2 & 816 & 42,802,670,736 & 327562190149087699\\
reverse, seed 1 & 1,256 & 42,973,502,544 & 327562190149087699\\
slack-first, seed 1 & 1,256 & 42,973,502,544 & 327562190149087699\\
\bottomrule
\end{tabular}
\end{table}

\subsection{Five-candidate check against a published value}
\label{sec:k5check}

Bruns and Ichim computed the five-candidate Condorcet probabilities exactly,
as volumes of polytopes in dimension 119 \cite{BrunsIchim2023}.  For the
probability $W_5$ that one fixed candidate among five is the Condorcet
winner, their result gives
\begin{center}
\ttfamily\small
W\_5 =
152158909591772848299281718306203639604296976845869222331647323185987\\
/\ 1010827262551214358630401511004028249102084136257935356483840264634368,
\end{center}
with denominator $2^{169}3^{38}$.  Reversing every ranking identifies the
loss probability $I_{5,4}$ with $W_5$.

The construction of Sections~\ref{sec:chamber}--\ref{sec:vertex} applies
unchanged to five candidates, with the degree 719 replaced by
$(120+4)-5=119$.  By Proposition~\ref{prop:retained-dirichlet}, the sixteen
aggregated coordinates have Dirichlet parameters $24,6,4,6,24$ summing to
120, and the matrix has 5 rows and 124 actual columns.  The 20 column types
and the target $x_4$ are the same as in the main computation, so the cone
test and the 816 active type bases are also the same; only the
multiplicities and the degree change.  A five-candidate evaluation visits
$6{,}419{,}736$ duplicate-basis choices instead of $42{,}802{,}670{,}736$
and completes in a few seconds.

The evaluator was run for five candidates with auxiliary seed 1 and the
lexicographic perturbation at nine 61-bit primes.  All nine residues equal
the reductions of $W_5$ modulo the corresponding primes.  Repeating the
reconstruction of Section~\ref{sec:reconstruction} with these nine residues
and the bound $12^{119}$ from Remark~\ref{rem:denominator-general} leaves
exactly one admissible reduced fraction: the nine-prime modulus has 166
decimal digits, $12^{119}$ has 129, and the exhaustive search over the
$239\cdot120=28{,}680$ divisors $2^e3^f$ of $12^{119}$ retains only $W_5$
itself.  This check runs the complete method, from the grouped reduction
through the modular evaluation to the rational reconstruction, against a
value obtained with different mathematics and different software.

\subsection{Smaller exact instances}

An exact audit, separate from the main evaluator, applies the
basis formula to three smaller instances,
\[
 (K,r)\in\{(3,2),(4,2),(4,3)\}.
\]
The three target values are independent of the six-candidate computation.
For $(K,r)=(3,2)$, reversal identifies the target with the fixed-candidate
Condorcet-winner probability $5/16$ \cite{GehrleinFishburn1976}.  For
$(K,r)=(4,3)$, reversal likewise identifies the target with the fixed-candidate
winner probability $1717/8192$ \cite{Gehrlein2001}.  For $(K,r)=(4,2)$, the
aggregated parameters given by Proposition~\ref{prop:retained-dirichlet} are
$8,4,4,8$, so the proof of Lemma~\ref{lem:s2} applies with the shapes 240
and 120 replaced by 8 and 4 and gives
\[
 s_2=1-8\int_0^\infty e^{-2x}P_8(x)R_4(x)\,dx=\frac{231}{1024},
 \qquad I_{4,2}=\frac{1+s_2}{4}=\frac{1255}{4096}.
\]
The audit obtains the reductions of $5/16$, $1255/4096$, and
$1717/8192$, respectively, modulo $2^{61}-1$.
Reversing only the denominator factors gives the negative of each target,
while reversing both the numerator and denominator gives the target.  The main evaluator gives the same three residues.

\section{Reproducibility}
\label{sec:reproducibility}

The \href{https://github.com/bogdan27182/condorcet-paper}{paper repository}
contains the exact fractions, the saved modular residues and the programs
used to check and regenerate them. The verifier
reconstructs the result from the saved residues. The evaluator can
recompute those residues from the basis formula.

The inexpensive verification stage uses exact integer arithmetic to repeat
the Chinese remainder reconstruction, the exhaustive search over the divisors
of $12^{719}$, the uniqueness check, and the comparisons with the three
excluded primes.  Separate audit programs recompute the second sign moment,
enumerate the relevant determinants and active type bases, test the sign
convention on small chambers with known exact values, and compare alternative
boundary perturbation orders.  The complete two-opponent calculation can also
be rerun quickly and compared with its independently derived exact value, and
the five-candidate evaluations of Section~\ref{sec:k5check} rerun in a few
seconds per prime.  None of these checks recomputes a full six-candidate
four-opponent residue.

The evaluator is run on one prime at a time.
Each four-opponent prime
processes the $42{,}802{,}670{,}736$ duplicate-basis choices of
Table~\ref{tab:matrix-audit}, each with 719 denominator factors, or about
$3\times10^{13}$ modular multiplications, so a full regeneration is
substantially more expensive than the verification stage.  For the 31 runs
with recorded timings, one prime took between 2.9 and 17.0 hours of wall
time on Linux machines running 16, 32, or 64 threads; the complete
residue set was accumulated on four machines.
Runs with different primes, auxiliary seeds, or perturbation orders use
independent checkpoints.  The number of threads may be chosen to match
the available machine, and the recorded residues can therefore be regenerated
one at a time or as the complete reconstruction set.

\section*{Acknowledgments}

The authors used AI assistants to explore candidate constructions, draft
proofs, and write software. The authors take responsibility for the
mathematical statements, computations, and text.

\clearpage
\appendix

\section{Exact fractions}
\label{app:fractions}

Line breaks inside the following integers are for display; the lines in each
block are concatenated.  The exact four-opponent loss probability is
$I_{6,4}=N_I/D_I$, where
\begin{flushleft}
\small\ttfamily
N\_I =\\[0.4em]
1063560480781587253857331147861707240134026870259689349347567832073609\\
1271675374532128884115312256337277929664613396801416977434107280714617\\
7751625928031077245709935738935763142335881852781452709306977932484910\\
6107955788371654597274164693534182210365811801322234137936487921040352\\
7227643801659412660840233880363040959089169854307944690890029909975933\\
9423488222912438493499763147790594898540915175024610302393337234313273\\
1437469423829114291579926085155
\end{flushleft}
\begin{flushleft}
\small\ttfamily
D\_I =\\[0.4em]
7096560680003689902263703971276503397912698409539054457891600200013872\\
1402612799267481434530989573637824878259005323632863943230748940295124\\
4971062148691446586540354402999721821069441797562044529733691447057933\\
3249675378812977001520719974980257817159352677079079584433487763313835\\
9076522889325223926149574864613475861690808708813653073874414815380179\\
3198123695547899466070097922930499873846904093944121756815409001828748\\
6657781345715827747827153371136
\end{flushleft}
Its denominator factorization is $D_I=2^{1065}3^{273}$.

The paradox probability is $L_6=C/D$, where
\begin{flushleft}
\small\ttfamily
C =\\[0.4em]
7437787552148113274106272831351014963412674506566075159835852751253589\\
4251749480316212183960091076589515151034020501699132469417856894897668\\
3121916314177731720274634718052309455177871389186190263455475488510788\\
9793679732094385440254592657508699559673622221718344043787339965882395\\
5976147971315311306119486986982805454431164780069491123402392835085443\\
9535856220113290584310660948819957783923082527799623971968743419960449\\
745538844521411888956136229201
\end{flushleft}
\begin{flushleft}
\small\ttfamily
D =\\[0.4em]
2365520226667896634087901323758834465970899469846351485963866733337957\\
3800870933089160478176996524545941626086335107877621314410249646765041\\
4990354049563815528846784800999907273689813932520681509911230482352644\\
4416558459604325667173573324993419272386450892359693194811162587771278\\
6358840963108407975383191621537825287230269569604551024624804938460059\\
7732707898515966488690032640976833291282301364648040585605136333942916\\
2219260448571942582609051123712
\end{flushleft}
The final denominator satisfies $D=2^{1065}3^{272}$.

\end{document}